\documentclass[a4paper,english,12pt]{amsart}
\usepackage[utf8]{inputenc}
\usepackage{amsmath,amsthm,amssymb}
\usepackage{mathtools}
\usepackage{babel}
\usepackage[hidelinks]{hyperref}

\usepackage{xcolor}

\definecolor{blue}{rgb}{0,0,0.8}
\definecolor{red}{rgb}{0.8,0,0}
\definecolor{green}{rgb}{0,0.8,0}
\definecolor{darkblue}{rgb}{0,0,0.4}
\definecolor{darkred}{rgb}{0.4,0,0}
\definecolor{darkgreen}{rgb}{0,0.4,0}

\pdfpagewidth\paperwidth
\pdfpageheight\paperheight
\theoremstyle{plain}
\newtheorem{theorem}{Theorem}[section]
\newtheorem{lemma}[theorem]{Lemma}
\newtheorem{proposition}[theorem]{Proposition}

\newtheorem{corollary}[theorem]{Corollary}

\theoremstyle{remark}
\newtheorem{remark}[theorem]{Remark}
\numberwithin{equation}{section}

\newcommand\supp{\operatorname{supp}}
\newcommand{\norm}[1]{\left\lVert#1\right\rVert}

\newcommand{\conv}{\mathop{\mathrm{conv}}}

\newcommand{\ft}[1]{\widehat{#1}}
\newcommand{\hf}{\widehat{f}}
\newcommand{\til}[1]{\widetilde{#1}}

\newcommand{\Tu}{{\mathcal T}}
\newcommand{\Om}{{\Omega}}
\newcommand{\FF}{\mathcal{F}}
\newcommand{\SSS}{\mathcal{S}}

\newcommand{\ve}{\varepsilon}
\newcommand{\vf}{\varphi}
\newcommand{\RR}{\mathbb R}
\newcommand{\Rd}{{\mathbb R}^d}
\newcommand{\ZZ}{\mathbb Z}
\newcommand{\TT}{\mathbb T}
\newcommand{\NN}{\mathbb N}
\newcommand{\CC}{\mathbb C}

\newcommand{\I}{\mathrm{i}}
\newcommand{\e}{\mathrm{e}}

\begin{document}


\title{On the generalised triangle function, \\ convolution roots, and Tur\'an's problem}

\author[Berdysheva, Ramabulana, R\'ev\'esz]{Elena E. Berdysheva, Mita D. Ramabulana, Szil\'ard Gy. R\'ev\'esz}

\address{Elena E. Berdysheva
\newline  \indent University of Cape Town,
\newline  \indent South Africa}

\email{elena.berdysheva@uct.ac.za}

\address{Mita D. Ramabulana
\newline  \indent University of Pretoria,
\newline  \indent South Africa}

\email{ramabulanamd@gmail.com}

\address{Szil\'ard Gy. R\'ev\'esz
\newline  \indent HUN-REN R\'enyi Institute of Mathematics,
\newline  \indent Budapest, Re\'altanoda utca 13--15, 1053 Hungary}

\email{revesz.szilard@renyi.hu}

\date{}

\dedicatory{In memory of Roman Akopyan, a talented mathematician and a good friend}

\begin{abstract}
We consider Tur\'an's extremal problem for the interior of a convex body~$K$ symmetric about the origin in $\Rd$. We call $K$ a Tur\'an domain if the extremal value is $2^{-d}|K|$. We consider several variants of Tur\'an's extremal problem where we pose additional restrictions on admissible functions.  We establish the extremal value  $2^{-d}|K|$ and uniqueness of the extremal function  in the class of admissible functions with real-valued compactly supported convolution roots, and obtain a deficit formula for an arbitrary such admissible function. Furthermore, we show that restricting to functions with integrable convolution roots does not alter the extremal value of Tur\'an's problem. We revisit the connection of Tur\'an's problem with the Blaschke-Santal\'o inequality. Finally, interpreting the extremal problems as infinite dimensional linear programming optimization problems, through proving a strong duality theorem and demonstrating equivalence of the found strong duals, we deduce that for convex bodies the Turán problem has the same extremal value as the variant restricting to non-negative functions.
\end{abstract}

\maketitle


\section{Introduction} \label{section:introduction}

Let $G$ be a locally compact Abelian (LCA) group with identity $0$ and Haar measure~$m$. Recall that a function $f:G\to\CC$ is positive definite if
\[
\sum_{i,j=1}^n c_i\overline{c_j}f(x_i-x_j)\geq0
\]
for every $n\in\NN$, $c_1,\ldots,c_n\in\CC$ and $x_1,\ldots,x_n\in G$.

Let $\Om$ be a Borel subset of $G$ with $\Om=-\Om$ and $0\in\Om^\circ$, where $\Om^\circ$ denotes the interior of $\Om$. Denote by $\FF(\Om)$ the collection of continuous, integrable, real-valued positive definite functions $f$ on $G$ satisfying
\[
f(0)=1,\qquad f=0\ \text{on }G\setminus\Om.
\]
Tur\'an's extremal problem consists in determining the extremal value
\[
\Tu(\Om):=\sup_{f\in\FF(\Om)}\int_G f\,\textup{d}m.
\]
Observe that $\Tu(\Om)\leq m(\Om)$, since $|f(x)|\leq f(0)=1$ for $f\in\FF(\Om)$ and $x\in G$. In particular, the extremal value is finite whenever $m(\Om)<\infty$.

In defining $\FF(\Om)$ we have imposed no sign condition on $f$. In this paper we shall also be concerned with the subclass of non-negative admissible functions, i.e.,
\[
\FF_+(\Om):=\{f\in\FF(\Om):f(x)\geq0\text{ for all }x\in G\},
\]
and the corresponding extremal value
\[
\Tu_+(\Om):=\sup_{f\in\FF_+(\Om)}\int_G f\,\textup{d}m.
\]
Unless otherwise specified, the functions in the admissible classes considered below are real-valued.

In $\Rd$ we use Lebesgue measure and write $|E|$ for the measure of a measurable set~$E$. By a convex body we mean a compact convex set with non-empty interior. Let $K$ be such a body symmetric about the origin, i.e., $K=-K$. We denote by $\Delta_K$ the normalised self-convolution of the characteristic function of $K/2$ (see~\eqref{eq:triangle}). Since $K=-K$, this is also the normalised autocorrelation of the characteristic function of $K/2$. The function $\Delta_K$, called the \emph{generalised triangle function}, belongs to $\FF_+(K^\circ)$. Hence
\begin{equation}\label{eq:Triangle_TuPlus_Tu}
2^{-d}|K|\leq\Tu_+(K^\circ)\leq\Tu(K^\circ).
\end{equation}

Siegel first considered this extremal problem in an attempt to improve Minkowski's lattice point theorem for ellipsoids~\cite{Siegel}. For a historical account of Siegel's paper see~\cite{RevTuran} and for a discussion of its mathematical content see~\cite{Ramabulana-thesis}. It appears that Siegel was the first to apply extremal problems for positive definite functions to estimates in geometric and combinatorial problems. A close relative of Tur\'an's problem---the Delsarte extremal problem---proved itself to be very useful in many important questions, including densities of sphere packings. We refer to e.g.~\cite{AB-paper,C-paper,Ramabulana-thesis} for details and references.

Much later and apparently unaware of Siegel's work, Tur\'an considered the analogous problem for symmetric intervals $\Om=(-h,h)$ in the torus $\TT=\RR/\ZZ$. Stechkin~\cite{Stechkin} attributed the problem to Tur\'an, whose name it has since borne. On the torus $\TT$ and for a symmetric interval the exact value was described by Ivanov and his school, see~\cite{Ivanov:all_h,IDG}. For the history of the problem we refer  to R\'ev\'esz~\cite{RevTuran}, and for applications see again~\cite{AB-paper,C-paper,Ramabulana-thesis} and references therein. Various generalisations of this problem have been studied on locally compact groups, homogeneous spaces and Gelfand pairs, see, e.g.,~\cite{AB-paper,C-paper,ExpoMath, Ramabulana-homogeneous}.

It has long been conjectured that $\Tu(K^\circ)=2^{-d}|K|$ for every origin-symmetric convex body $K$, and, moreover, that the only extremal function is $\Delta_K$. We shall distinguish between the two assertions. Following Kolountzakis and R\'ev\'esz~\cite{Kolountzakis-Revesz}, we call $\Om$ a \emph{Tur\'an domain} if the first assertion holds. For the Euclidean ball this was proved by Siegel~\cite{Siegel} and subsequently by Gorbachev~\cite{Gorbachev} and Kolountzakis and R\'ev\'esz~\cite{Kolountzakis-Revesz}. Moreover, Kolountzakis and R\'ev\'esz~\cite{Kolountzakis-Revesz} proved that every convex spectral domain is a Tur\'an domain. By the theorem of Lev and Matolcsi~\cite{Mat-Lev}, the convex spectral domains in $\Rd$ are precisely the convex translational tiles for which the Tur\'an property was established independently by Arestov and Berdysheva~\cite{Arestov}.

The conjecture above has been recently disproved. Gorbachev~\cite{Gorbachev:octagon} has shown that the regular octagon in the plane is not a Tur\'an domain. Thus, we now know that there exists Tur\'an and non-Tur\'an origin-symmetric convex bodies.

If equality  $\Tu(K^\circ)=2^{-d}|K|$ holds, i.e., if $K$ is a Tur\'an domain, then inequalities~\eqref{eq:Triangle_TuPlus_Tu} imply that we may restrict ourselves to non-negative functions in the definition of $\Tu(K^\circ)$. The equality $\Tu_+(K^\circ)=\Tu(K^\circ)$ alone, however, does not determine their common value.

In the present paper we consider Tur\'an's problem and some of its variants for the interior $\Om$ of a convex body $K\subset\Rd$ symmetric about the origin, with special focus on the situations where the extremal value is $2^{-d}|K $. Our approach is to consider convolution roots of the admissible functions. As we recall in Section~\ref{section:triangle}, every $f\in\FF(\Om)$ admits a representation $f=g\star\widetilde{g}$ with $g\in L^2(\Rd)$ real-valued. In the case of $\Delta_K$ we may take $g=|K/2|^{-1/2}\chi_{K/2}$. In particular, this convolution root is compactly supported and constant on its support.

In Section~\ref{section:compact} we show that the existence of a compactly supported convolution root~$g$ of an admissible function $f$ already implies that $\int_{\Rd}f\leq 2^{-d}|K|$. Moreover, equality holds only for $\Delta_K$. In Section~\ref{section:averaging} we express the difference between the two sides of this inequality as a sum of two non-negative terms by averaging $g$ over the convex hull of its support. The assumption that $g$ be integrable has a different consequence. Indeed, in Section~\ref{section:l1_approximation} we show that restricting the supremum to functions admitting an integrable convolution root leaves $\Tu(\Om)$ unchanged.

In Section~\ref{section:polar} we revisit the Blaschke-Santal\'o inequality.  The connection of Tur\'an's problem with the Blaschke--Santal\'o inequality was discovered by Bianchi and Kelly~\cite{Bianchi-Kelly}. We follow their method and show that in the course of proving the latter inequality one obtains also an upper estimate for the difference of the two extremal values considered here.

Finally, using the duality argument of Broucke and R\'ev\'esz~\cite{BrouckeRevesz}, in Section~\ref{section:duality} we compare $\Tu_+(\Om)$ and $\Tu(\Om)$. We show that if $\Tu_+(\Om)$ admits an extremal function which is strictly positive on $\Om$, then $\Tu_+(\Om)=\Tu(\Om)$. In particular, $\Tu(\Om) = 2^{-d}|K|$ if and only if $\Tu_+(\Om) = 2^{-d}|K|$.

This nice application of the duality theory for the Tur\'an problem and more general Delsarte type problems follows a series of works~\cite{AB-paper, C-paper, BrouckeRevesz} where strong duality statements were obtained in different variants of settings of Delsarte type and Tur\'an's problems on locally compact Abelian groups and Gelfand pairs. We refer to these papers for an account of known results and references. In particular, a strong duality statement for Tur\'an's problem on $\Rd$ in the case when $K$ is an Euclidean ball was obtained by Gabardo~\cite{Gabardo}. For much more general sets in $\RR^d$, satisfying a so-called \emph{continuous boundary condition}, Kolountzkais, Lev and Matolcsi~\cite{KLM} proved strong duality for the Turán problem very recently. However, it was the dual cones formula approach~\cite{C-paper, BrouckeRevesz} that allowed to obtain such duality results in the full generality of LCA groups, and even without topological restrictions on the underlying set $\Omega$.

Henceforth $G=\Rd$, $K$ is an origin-symmetric convex body and $\Om=K^\circ$. For a measurable set $E\subseteq\Rd$, denote by $\chi_E$ its characteristic function and by $\conv E$ its convex hull. For a continuous function its support is the closure of its non-zero set. For a locally integrable function we use the essential support, namely the complement of the largest open set on which it vanishes almost everywhere. Note that the requirement $f=0$ on $\Rd\setminus\Om$ differs from the requirement $\supp f\subseteq\Om$. Since $K=\overline\Om$, for continuous $f$ it is equivalent to $\supp f\subseteq K$. Indeed, the latter inclusion implies that $f$ vanishes outside $K$ and hence, by continuity, also on $\partial K$. We shall use this equivalence throughout.


\section{The generalised triangle function and autocorrelations}
\label{section:triangle}

\subsection{The generalized triangle function}
We first recall the one-dimensional Tur\'an problem and its relation to the triangle function. We then formulate the corresponding conjecture for convex bodies in $\Rd$ and discuss the representation of the admissible functions as autocorrelations.

For a function $g$ on $\Rd$ put $\widetilde{g}(x)=\overline{g(-x)}$. We shall use the conventions
\[
(g\star h)(x)=\int_{\Rd}g(y)h(x-y)\,\textup{d}y,\qquad
\ft{g}(\xi)=\int_{\Rd}g(x)\e^{-2\pi\I x\cdot\xi}\,\textup{d}x
\]
whenever the respective integrals exist. For $g\in L^2(\Rd)$ we understand $\ft{g}$ in the sense of Plancherel.

Consider first an interval $I=[-h,h]$, where $h>0$. Since $I/2=[-h/2,h/2]$, we have
\[
\frac{(\chi_{I/2}\star\widetilde{\chi_{I/2}})(x)}{|I/2|}
=\frac{|(I/2)\cap(x+I/2)|}{|I/2|}
=\max\{1-|x|/h,0\}.
\]
This function belongs to $\FF(I^\circ)$ and its integral is $h$. Hence $\Tu(I^\circ)\geq h$. For the reverse inequality we use a periodisation argument (see also~\cite{KRgroups}). Let $f\in\FF(I^\circ)$ and put
\[
P(x):=\sum_{k\in\ZZ}f(x+kh).
\]
Since $f$ has compact support, the sum is locally finite and $P$ is a continuous $h$-periodic function. Furthermore, $P(0)=1$, since $f$ vanishes at the endpoints of $I$ and outside $I$. For $n\in\ZZ$, denote by $c_n$ the $n$th Fourier coefficient of $P$. Then
$$
c_n
=\frac1h\int_0^h P(x)\e^{-2\pi\I nx/h}\,\textup{d}x
=\frac1h\sum_{k\in\ZZ}\int_{kh}^{(k+1)h} f(x)\e^{-2\pi\I nx/h}\,\textup{d}x
=\frac1h\hf(n/h) \geq0,
$$
where in the last step we refer to Fourier transform in $\RR$ and positive definiteness of~$f$. The sequence of Fej\'er means $\sum_{|n|\leq N} \left(1-\frac{|n|}{N+1}\right)c_n$ of the function $P$  at the origin is increasing in $N$. Since $P$ is continuous, it monotonically converges to $P(0) = 1$. Thus, we obtain for every $N\geq1$
$$
\frac1h\int_\RR f(x)\,\textup{d}x = c_0 \leq c_0+\sum_{1\leq |n|\leq N} \left(1-\frac{|n|}{N+1}\right)c_n  \le 1,
$$
whence $\int_\RR f\leq h$. Moreover,
$\int_\RR f=h$ if and only if $\hf(n/h)=0$ for every non-zero integer~$n$. In particular, $\Tu(I^\circ)=h$. 

In analogy with the expression for the triangle function on $I$, for an origin-symmetric convex body $K\subset\Rd$ we put
\begin{equation} \label{eq:triangle}
\Delta_K(x):=
\frac{(\chi_{K/2}\star\widetilde{\chi_{K/2}})(x)}{|K/2|}
=\frac{|(K/2)\cap(x+K/2)|}{|K/2|}.
\end{equation}
Clearly $\Delta_K(0)=1$. Furthermore, $\Delta_K$ is continuous and positive definite, being the autocorrelation of the $L^2$-function $|K/2|^{-1/2}\chi_{K/2}$. Since $K$ is convex and $K=-K$, we have $K/2-K/2=K$, whence $\supp\Delta_K\subseteq K$. Moreover, $\Delta_K$ is non-negative, so that $\Delta_K\in\FF_+(\Om)$. By Fubini's theorem,
\[
\Tu(\Om)\geq\Tu_+(\Om)\geq\int_{\Rd}\Delta_K(x)\,\textup{d}x
=\frac{|K/2|^2}{|K/2|}=\frac{|K|}{2^d}.
\]

Note that $\Delta_K$ is the autocorrelation of a function constant on $K/2$. It is natural to ask what can be said about possible representation as autocorrelation for arbitrary admissible $f$. We recall the relevant facts in the following subsection.

\subsection{Convolution roots}

The representation of $\Delta_K$ as an autocorrelation extends to every $f\in\FF(\Om)$, provided we impose no restriction on the support of the root.

By a \emph{convolution root} of $f$ we mean any (possibly complex-valued) function $g\in L^2(\Rd)$ such that $f=g\star\widetilde{g}$. Every $f\in\FF(\Om)$ has a real-valued convolution root. For the general existence result, see~\cite[Theorem~13.8.6]{Dixmier} and~\cite[33.24(a)]{Hewitt-Ross}. Here we recall the argument in our setting.

Recall that $f\in L^1(\Rd)$ is a continuous positive definite function, Thus, $\hf$ is bounded and continuous. Moreover, by Bochner's theorem (\cite[1.4.3]{RudinGroups}) and Fourier inversion (\cite[1.5.1]{RudinGroups}) (see in particular 1.5.1. Theorem (a)) $\hf \in L^1(\Rd)$ with
\[
\hf\geq0,\qquad \int_{\Rd}\hf(\xi)\,\textup{d}\xi=f(0)=1.
\]

Consequently $\sqrt{\hf}\in L^2(\Rd)$. By Plancherel's theorem, there exists $g\in L^2(\Rd)$ with $\ft{g}=\sqrt{\hf}$. Furthermore, since $f$ is real-valued and positive definite, it is even. Hence $\sqrt{\hf}$, and therefore also $g$, is real-valued and even.

To see that $g$ is indeed a convolution root of $f$, apply Plancherel's theorem to $g$ and its translate by $x$. We obtain
\[
(g\star\widetilde{g})(x)
=\int_{\Rd}g(y)\overline{g(y-x)}\,\textup{d}y
=\int_{\Rd}|\ft{g}(\xi)|^2\e^{2\pi\I x\cdot\xi}\,\textup{d}\xi=f(x).
\]

The root obtained by taking the non-negative square root of $\hf$ need not be compactly supported, even if $f$ admits a compactly supported root. Indeed, for the triangle function $f=\Delta_I$ corresponding to $I=[-h,h]$ we have
\[
\ft{\Delta_I}(\xi)=h\left(\frac{\sin(\pi h\xi)}{\pi h\xi}\right)^2.
\]
Since $\sqrt{\hf}$ is not differentiable at $1/h$, it cannot be the Fourier transform of a compactly supported function. On the other hand, $g=h^{-1/2}\chi_{I/2}$ is a compactly supported convolution root of $f$. Indeed, $\ft{g}$ changes sign at $1/h$ and $\sqrt{\hf}=|\ft{g}|$. Thus the identity $|\ft{g}|^2=\hf$ leaves us some freedom in the choice of the root.

In dimension one the Boas--Kac--Krein theorem~\cite{BoasKac} gives a possibly complex-valued convolution root supported in $[-h/2,h/2]$ whenever $\supp f\subseteq[-h,h]$. Ehm, Gneiting and Richards~\cite{EGR} call such roots \emph{Boas--Kac roots}. Furthermore, for a radial positive definite function on $\Rd$ supported in the ball of radius $h$ about the origin, they give necessary and sufficient conditions for the existence of a convolution root supported in the concentric ball of radius $h/2$.

Thus, whereas convolution roots exist for all admissible functions, the existence of a compactly supported root is an additional restriction. In the following section we determine the extremal value under this restriction.


\section{The extremal problem for compactly supported convolution roots}
\label{section:compact}

In this section we show that the extremal value is indeed $2^{-d}|K|$ if the admissible functions are restricted to those having a real-valued compactly supported convolution root. Furthermore, we determine the functions for which equality holds.

Denote by $L_c^2(\Rd)$ the space of real-valued square-integrable functions of compact support. Consider the collection
\begin{equation}\label{def:GK}
\mathcal G(K):=\{g\in L_c^2(\Rd):\ \|g\|_2=1,\quad
\supp(g\star\widetilde{g})\subseteq K\}.
\end{equation}
For every $g\in\mathcal G(K)$, the function $g\star\widetilde{g}$ is admissible for $\Tu(\Om)$. Indeed, it is continuous and positive definite, it vanishes outside $\Om$, and
$(g\star\widetilde{g})(0)=\|g\|_2^2=1$. We consider the corresponding extremal value
\[
\SSS(\Om):=\sup_{g\in\mathcal G(K)}\int_{\Rd}(g\star\widetilde{g})(x)\,\textup{d}x.
\]
Clearly $\SSS(\Om)\leq\Tu(\Om)$. Furthermore, by the existence of real-valued convolution roots established in Section~\ref{section:triangle}, replacing $L_c^2(\Rd)$ by $L^2(\Rd)$ in the definition of $\mathcal G(K)$ gives precisely the problem defining $\Tu(\Om)$.

We impose no restriction on the location of $\supp g$. Its size, however, is constrained by the inclusion $\supp(g\star\widetilde{g})\subseteq K$, as the following proposition shows.

\begin{proposition} \label{proposition:Turandomains}
Let $K$ be an origin-symmetric convex body in $\Rd$ and put $\Om=K^\circ$. Then
\[
\SSS(\Om)=\frac{|K|}{2^d}.
\]
Moreover, $\Delta_K$ is the unique extremal function for this problem. Its real-valued compactly supported convolution roots are precisely the functions
\[
g=\alpha\frac{\chi_{a+K/2}}{\sqrt{|K/2|}}\quad\text{almost everywhere},
\qquad a\in\Rd,\quad\alpha\in\{-1,1\}.
\]
\end{proposition}

\begin{proof}
Let $g\in\mathcal G(K)$ and put $f=g\star\widetilde{g}$. Denote by $S$ the essential support of $g$ and by $C$ the closed convex hull of $S$. Since $S$ is compact, so is $C$. Furthermore,
\[
\int_S g(x)^2\,\textup{d}x=f(0)=1,
\]
whence $|S|>0$. Consequently $C$ is a convex body.

We first estimate the measure of $C$. Since the closed convex hull of the support of $\widetilde{g}$ is $-C$, by the support theorem for convolutions (see~\cite[Theorem~4.3.3]{Hormander}) we have
\[
C-C=\conv\supp(g\star\widetilde{g}).
\]
Moreover, since $\supp f\subseteq K$ and $K$ is convex, we have $C-C\subseteq K$.

Although $C$ need not be symmetric about the origin, the Brunn--Minkowski inequality~\cite{Gardner} gives
\[
2|C|^{1/d}=|C|^{1/d}+|-C|^{1/d}
\leq |C-C|^{1/d}\leq |K|^{1/d}.
\]
Furthermore, as $g$ is square-integrable and of compact support, it is integrable, too. Therefore, by Fubini's theorem and the Cauchy--Schwarz inequality,
\begin{align*}
\int_{\Rd}f(x)\,\textup{d}x
&=\int_{\Rd}g(y)\left(\int_{\Rd}g(y-x)\,\textup{d}x\right)\,\textup{d}y
=\left(\int_S g(y)\,\textup{d}y\right)^2\\
&\leq |S|\int_S g(y)^2\,\textup{d}y
\leq |C|f(0)=|C|\leq 2^{-d}|C-C|\leq 2^{-d}|K|.
\end{align*}
Hence $\SSS(\Om)\leq 2^{-d}|K|$. The reverse inequality follows by taking $g=|K/2|^{-1/2}\chi_{K/2}$.

Suppose now that equality holds in the estimate for $\int_{\Rd}f$. Then there is equality in the Cauchy--Schwarz inequality, whence $g$ is constant almost everywhere on $S$. Furthermore,
\[
|S|=|C|=2^{-d}|C-C|=2^{-d}|K|.
\]

In particular, $2^d|C|=|C-C|$, and hence equality in the Brunn--Minkowski inequality implies that $C$ and $-C$ are \emph{homothetic}, that is, there exist $b\in\Rd$ and $\lambda>0$ such that $-C=b+\lambda C$. Since $|C|=|-C|>0$, we have
\[
|C|=|-C|=|b+\lambda C|=\lambda^d|C|,
\]
and hence $\lambda=1$. Putting $a=-b/2$, we obtain $-C=C-2a$. Moreover, by the convexity of $C$,
\[
C-C=C+C-2a=2(C-a).
\]

On the other hand, $C-C\subseteq K$ and $|C-C|=|K|$, whence $C-C=K$. Indeed, if $C-C\ne K$, then some point of $K^\circ$ would be outside the closed set $C-C$, since $K=\overline{K^\circ}$. Consequently $K\setminus(C-C)$ would contain an open ball, contrary to equality of the measures.

Thus $C=a+K/2$. Furthermore, since $S\subseteq C$ and $|S|=|C|$, we have $|C\setminus S|=0$. Hence $g$ is constant almost everywhere on $C$. The normalisation $\int_C g(x)^2\,\textup{d}x=1$ and the equality $|C|=|K/2|$ imply that the constant is $\alpha|K/2|^{-1/2}$ for some $\alpha\in\{-1,1\}$.

Conversely, let $g=\alpha|K/2|^{-1/2}\chi_{a+K/2}$ with $a\in\Rd$ and $\alpha\in\{-1,1\}$. By a change of variables,
\[
(g\star\widetilde{g})(x)
=\frac1{|K/2|}\int_{\Rd}\chi_{K/2}(y-a)\chi_{K/2}(y-a-x)\,\textup{d}y
=\Delta_K(x).
\]
Consequently, $\Delta_K$ is the unique extremal function for $\SSS(\Om)$, and we have also obtained all
its real-valued compactly supported convolution roots.
\end{proof}

\begin{remark}
The proof for the ball given in~\cite{Kolountzakis-Revesz} relies on a decomposition theorem of Rudin~\cite{Rudin}. In fact, in the case of the unit ball $B$, after averaging over rotations and smoothing, one obtains a decomposition of the resulting function in the form $f=\sum_j g_j\star\widetilde{g_j}$, where the $g_j$ are all supported in the half-ball $B/2$. The Cauchy--Schwarz estimate in the preceding proof applies also to complex-valued roots, with the squared integral replaced by its squared modulus, and hence applies to each $g_j$.

In our case there is only one summand and we do not require that $\supp g\subseteq K/2$. Moreover, for the purpose of proving that $\Tu(\Om) = 2^{-d}|K|$ for a certain body $K$ it would suffice to have, for any $f\in\FF(\Om)$, a representation of the above form with $\supp g_j\subseteq K/2$ for all $j$.

Indeed, if $f=\sum_j g_j\star\widetilde{g_j}$, then evaluating at zero gives $\sum_j\norm{g_j}_2^2=1$. Moreover, by the Cauchy--Schwarz inequality $|(g_j\star\widetilde{g_j})(x)|\leq\norm{g_j}_2^2$. The series therefore converges uniformly, and as all its terms vanish outside $K$, we may integrate term by term to obtain
\[
\int_{\Rd}f(x)\,\textup{d}x=\sum_j\left|\int_{K/2}g_j(x)\,\textup{d}x\right|^2
\leq |K/2|\sum_j\norm{g_j}_2^2=|K/2|.
\]
\end{remark}

The proof of Proposition~\ref{proposition:Turandomains} gives two sources for deviation of the integral of an admissible function from the value $2^{-d}|K|$: the measure of the convex hull of the support of the convolution root and the variation of the root on that convex hull. In the following section we relate these two quantities to the difference between the value $2^{-d}|K|$ and the integral of an admissible function.


\section{Averaging a convolution root and the deficit formula}
\label{section:averaging}

\subsection{Replacing the convolution root by its average}

We now give a quantitative form of Proposition~\ref{proposition:Turandomains}. For this purpose we shall average a convolution root over a set containing its support and compare the autocorrelation of the resulting function with the original one.

In the proof of Proposition~\ref{proposition:Turandomains} we applied the Cauchy--Schwarz inequality on the essential support $S$ of $g$ and subsequently used $|S|\leq |C|$, where $C$ is the closed convex hull of $S$. Since $g$ vanishes almost everywhere on $C\setminus S$, we have
\[
\int_C g=\int_S g,\qquad \int_C g^2=\int_S g^2.
\]
The averages of $g$ over $S$ and $C$, however, need not coincide.

Replacing $g$ on $C$ by its average preserves the integral of $g$ and hence also that of $g\star\widetilde{g}$. On the other hand, the value of the autocorrelation at the origin may decrease. We first compute the resulting increase in the integral after normalisation and subsequently verify the support condition.

Let $g\in\mathcal G(K)$, put $f=g\star\widetilde{g}$ and suppose that $g$ vanishes almost everywhere outside a measurable set $E$ of finite positive measure. On the one hand,
\[
1=f(0)=\int_E g(x)^2\,\textup{d}x.
\]
On the other hand, by the Cauchy--Schwarz inequality $g\in L^1(\Rd)$, and hence, by Fubini's theorem,
\[
\int_{\Rd} f(x)\,\textup{d}x
=\int_{\Rd}g(y)\left(\int_{\Rd}g(y-x)\,\textup{d}x\right)\,\textup{d}y
=\left(\int_E g(x)\,\textup{d}x\right)^2 .
\]
Hence, by another application of the Cauchy--Schwarz inequality, $\int_{\Rd}f\leq |E|$, with equality if and only if $g$ is constant almost everywhere on $E$.

To evaluate the difference $|E|-\int_{\Rd}f$, we subtract from $g$ its average over $E$. Expanding the square and using the preceding equalities, we obtain
\begin{align*}
\int_E\left|g(x)-\frac1{|E|}\int_E g(y)\,\textup{d}y\right|^2\,\textup{d}x
&=\int_E g(x)^2\,\textup{d}x-\frac1{|E|}\left(\int_E g(x)\,\textup{d}x\right)^2\\
&=1-\frac1{|E|}\int_{\Rd}f(x)\,\textup{d}x .
\end{align*}
Equivalently,
\begin{equation} \label{eq:meanloss}
|E|-\int_{\Rd}f(x)\,\textup{d}x
=|E|\int_E\left|g(x)-\frac1{|E|}\int_Eg(y)\,\textup{d}y\right|^2\,\textup{d}x .
\end{equation}
Denote by $m_E$ the average of $g$ over $E$, i.e., $m_E=|E|^{-1}\int_Eg(y)\,\textup{d}y$. The function $m_E\chi_E$ is thus constant on $E$ and has the same integral as $g$. More precisely,
\[
\int_{\Rd}m_E\chi_E(x)\,\textup{d}x=\int_{\Rd}g(x)\,\textup{d}x,\qquad
\norm{m_E\chi_E}_2^2=|E|m_E^2=\frac{1}{|E|}\int_{\Rd}f(x)\,\textup{d}x.
\]
If $m_E\ne0$, normalising $m_E\chi_E$ in $L^2(\Rd)$ gives, apart from the sign, $|E|^{-1/2}\chi_E$. If $m_E=0$, we cannot normalise the average, but we may still take $|E|^{-1/2}\chi_E$ as a convolution root for comparison. In either case the resulting function
\[
F_E:=\frac{\chi_E\star\widetilde{\chi_E}}{|E|}
\]
satisfies $F_E(0)=1$ and $\int_{\Rd}F_E=|E|$. Therefore also the right-hand side of \eqref{eq:meanloss} is precisely the increase in the integral on passing from $f$ to $F_E$.

For an arbitrary set $E$ as above, $F_E$ need not vanish outside $\Om$. However, when $E$ is the closed convex hull of the essential support of $g$, the support condition is preserved. This is the content of the following argument, which gives the desired expression for the deficit.

\begin{proposition} \label{proposition:deficit}
Let $K$ be an origin-symmetric convex body in $\Rd$ and put $\Om=K^\circ$. Let $g\in\mathcal G(K)$ and put $f=g\star\widetilde{g}$. Denote by $C$ the closed convex hull of the essential support of $g$. Then
\begin{equation} \label{eq:rootloss}
\frac{|K|}{2^d}-\int_{\Rd}f(x)\,\textup{d}x
=\left(\frac{|K|}{2^d}-|C|\right)
+|C|\int_C\left|g(x)-\frac1{|C|}\int_Cg(y)\,\textup{d}y\right|^2\,\textup{d}x ,
\end{equation}
where both summands on the right-hand side are non-negative. Equality $\int_{\Rd} f=2^{-d}|K|$ holds if and only if, for some $a\in\Rd$ and $\alpha\in\{-1,1\}$,
\[
g=\alpha\frac{\chi_{a+K/2}}{\sqrt{|K/2|}}\quad\text{almost everywhere}.
\]
\end{proposition}

\begin{proof}
Since $g$ is compactly supported, so is $\widetilde{g}$, and the closed convex hull of the support of $\widetilde{g}$ is $-C$. It follows from the support theorem for convolutions~\cite[Theorem~4.3.3]{Hormander} that
\[
C-C=\conv\supp(g\star\widetilde{g})
\subseteq K,
\]
where the inclusion follows from the convexity of $K$. Hence
\[
\supp(\chi_C\star\widetilde{\chi_C})\subseteq C-C\subseteq K.
\]
Thus $\chi_C/\sqrt{|C|}\in\mathcal G(K)$, so that the function $F_C$ obtained by averaging is admissible for $\SSS(\Om)$.

Furthermore, by the Brunn--Minkowski inequality, $2^d|C|\leq|C-C|\leq|K|$. Applying \eqref{eq:meanloss} with $E=C$ and adding $2^{-d}|K|-|C|$ to both sides give \eqref{eq:rootloss}. Hence both terms are non-negative. Taking $g=|K/2|^{-1/2}\chi_{K/2}$ makes both vanish, which gives once more the value of $\SSS(\Om)$.

Suppose now that equality holds. Then each of the two non-negative terms on the right-hand side of~\eqref{eq:rootloss} vanishes. Thus $|C|=2^{-d}|K|$ and $g$ is constant almost everywhere on $C$. The equality case is precisely that of Proposition~\ref{proposition:Turandomains}.
\end{proof}

In particular, let $\delta\geq0$ and suppose that $\int_{\Rd}f\geq 2^{-d}|K|-\delta$. Since the two terms in~\eqref{eq:rootloss} are non-negative, we have
\[
|C|\geq 2^{-d}|K|-\delta,\qquad
\norm{g-m_C\chi_C}_2^2\leq \frac{\delta}{|C|}.
\]
Thus the deficit controls both the loss of measure of $C$ and the error incurred in replacing~$g$ by its average on $C$. We next make an observation about the sign of the admissible functions when their convolution roots are compactly supported.

\begin{remark}[Non-negative competitors and compactly supported roots] \label{remark:non_negative_roots}
Let $f\in\FF(\Om)$ have a compactly supported (possibly complex-valued) convolution root $g\in L^2(\Rd)$. Denote by $S$ the essential support of $g$. By the support theorem used in Proposition~\ref{proposition:Turandomains},
\[
S-S\subseteq\conv S-\conv S=\conv\supp f\subseteq K.
\]
Put $F:=|g|\star\widetilde{|g|}$. Since the support of $F$ is contained in $S-S$, the function $F$ vanishes outside $K$ and hence also on $\partial\Om$, by continuity. Moreover, $F$ is positive definite and non-negative, and $F(0)=\|g\|_2^2=f(0)=1$. Thus $F\in\FF_+(\Om)$ and
\[
\int_{\Rd}F(x)\,\textup{d}x
=\left(\int_{\Rd}|g(x)|\,\textup{d}x\right)^2
\geq\left|\int_{\Rd}g(x)\,\textup{d}x\right|^2
=\int_{\Rd}f(x)\,\textup{d}x .
\]
Suppose that equality holds. Choose $\alpha\in\CC$, $|\alpha|=1$, so that $\alpha\int_{\Rd}g=|\int_{\Rd}g|$. Then the non-negative function $|g|-\operatorname{Re}(\alpha g)$ has integral zero. Hence $\operatorname{Re}(\alpha g)=|g|=|\alpha g|$ almost everywhere. Consequently $\alpha g=|g|$ almost everywhere, and, since $|\alpha|=1$,
\[
F=(\alpha g)\star\widetilde{\alpha g}
=|\alpha|^2g\star\widetilde{g}=f.
\]
Hence the inequality is strict whenever $f$ takes negative values.

In particular, every sign-changing extremal function for $\Tu(\Om)$ has no compactly supported convolution root of either kind. If some extremal function for a certain body $K$ has a compactly supported root, replacing it as above gives a non-negative extremal function with a real compactly supported root. Proposition~\ref{proposition:Turandomains} then gives $\Tu(\Om)=\Tu_+(\Om)=2^{-d}|K|$ for that $K$. Conversely, if $\Tu(\Om) = 2^{-d}|K|$, then $\Delta_K$ is an extremal function having a compactly supported non-negative root.
\end{remark}

\subsection{Non-negative convolution roots}

In Remark~\ref{remark:non_negative_roots} the compactness of the support of $g$ was needed to justify replacing $g$ by $|g|$. We now show that if $g$ is already non-negative, then the compactness of the support of its autocorrelation implies the compactness of the support of $g$ itself.

\begin{proposition} \label{proposition:non-negative}
Let $K$ be an origin-symmetric convex body in $\Rd$ and put $\Om=K^\circ$. Let $f\in\FF(\Om)$ and suppose that $f=g\star\widetilde{g}$ for some non-negative $g\in L^2(\Rd)$. Denoting the essential support of $g$ by $E$, we have
\[
\supp f=E-E\subseteq K.
\]
In particular, $g$ is compactly supported and $f$ is admissible for $\SSS(\Om)$. If, in addition, $E=-E$, then $E\subseteq K/2$.
\end{proposition}

\begin{proof}
Let $a,b\in E$ and let $W$ be an arbitrary open neighbourhood of $a-b$. We may choose bounded open neighbourhoods $U$ and $V$ of $a$ and $b$, respectively, such that $U-V\subseteq W$. By the definition of essential support and the non-negativity of $g$, both $\int_U g$ and $\int_V g$ are strictly positive. Moreover, these integrals are finite by the Cauchy--Schwarz inequality. Hence, by Tonelli's theorem and the change of variables $z=y-t$,
$$
\int_W f(t)\,\textup{d}t
=\int_{\Rd}g(y)\int_{\Rd}\chi_W(y-z)g(z)\,\textup{d}z\,\textup{d}y
\geq\int_U g(y)\,\textup{d}y\int_V g(z)\,\textup{d}z>0.
$$
Hence $f$ does not vanish identically on $W$. As $W$ was arbitrary, $a-b\in\supp f$, proving that $E-E\subseteq\supp f\subseteq K$.

Since $\norm{g}_2^2=f(0)=1$, the set $E$ is non-empty. Fix $b\in E$. From $E-E\subseteq K$ we have $E-b\subseteq K$ and hence $E\subseteq b+K$. As $E$ is closed and $b+K$ is compact, so is $E$.

We show the reverse inclusion $\supp f\subseteq E-E$. Since $E$ is compact, $E-E$ is closed. For $x\notin E-E$ we have $E\cap(x+E)=\varnothing$, whence
\[
f(x)=\int_{\Rd}g(y)g(y-x)\,\textup{d}y=0.
\]
Consequently $f$ vanishes on the open set $\Rd\setminus(E-E)$, proving the asserted equality.

Finally, suppose $E=-E$, as is the case, in particular, when $g$ is even. Then for each $a\in E$ we have $2a=a-(-a)\in E-E\subseteq K$, as asserted.
\end{proof}

The assumption $E=-E$ in the last assertion cannot be omitted. Indeed, translating~$g$ leaves $g\star\widetilde{g}$ unchanged. For the following consequence only the compactness of $E$ is needed. If an extremal function for $\Tu(\Om)$ has a non-negative convolution root, then, by Propositions~\ref{proposition:non-negative} and~\ref{proposition:Turandomains}, it is $\Delta_K$ and $\Tu(\Om)=2^{-d}|K|$. This argument does not exclude the existence of another extremal function having no such root. We shall now relax the requirement of compact support to integrability, and show that the resulting extremal value is the same as that of the original Tur\'an problem.


\section{Approximation by functions with integrable convolution roots}
\label{section:l1_approximation}

In the preceding two sections we considered compactly supported or non-negative convolution roots. We now investigate the consequences of imposing only integrability on a root. For the identity
\[
\int_{\Rd}(g\star\widetilde{g})(x)\,\textup{d}x
=\left(\int_{\Rd}g(x)\,\textup{d}x\right)^2
\]
it suffices, however, that the real-valued function $g$ be integrable.

We shall show that replacing $L_c^2(\Rd)$ by $L^1(\Rd)\cap L^2(\Rd)$ in the definition~\eqref{def:GK} of $\mathcal G(K)$ (and retaining real-valued roots) gives $\Tu(\Om)$ as the corresponding supremum. To this end, we approximate each $f\in\FF(\Om)$ in $L^1(\Rd)$ by functions in $\FF(\Om)$ having integrable convolution roots.

For this purpose we restrict $f$ to a lattice and interpolate between its values at the lattice points. In connection with the periodic Tur\'an problem, Gorbachev and Manoshina~\cite[Lemma~2, formula~(5)]{GMlinear} considered piecewise linear functions with prescribed values at equidistant points. Furthermore, in the proof of their Theorem~1, Kolountzakis and R\'ev\'esz~\cite{KRpointwise} convolved a positive definite discrete measure with a triangle function to obtain a positive definite function with the required support. We use both ideas and modify the coefficient at the origin to ensure the existence of an integrable convolution root.

\pagebreak[3]
\begin{proposition} \label{proposition:integrable}
Let $K$ be an origin-symmetric convex body in $\Rd$ and put $\Om=K^\circ$. Given $f\in\FF(\Om)$, there exists a sequence $(f_n)_{n\in\NN}$ in $\FF(\Om)$ which converges to $f$ both uniformly on $\Rd$ and in $L^1(\Rd)$ and such that each $f_n$ has a real-valued convolution root $g_n\in L^1(\Rd)\cap L^2(\Rd)$. Moreover, there is a sequence $(h_n)_{n\in\NN}$ of positive numbers with $h_n\to0$ such that each $g_n$ is constant almost everywhere on each of the cubes $h_n k+[-h_n/2,h_n/2]^d$, $k\in\ZZ^d$, and
\[
\int_{\Rd}(1+|x|)^m|g_n(x)|\,\textup{d}x<\infty\qquad (m=0,1,2,\ldots).
\]
In particular, restricting the supremum in the definition of $\Tu(\Om)$ to functions admitting such a convolution root does not alter its value.
\end{proposition}

\begin{proof}
First observe that it suffices to consider the case $\supp f\subseteq\Om$. Indeed, for $0<\lambda<1$ put $f_\lambda(x):=f(x/\lambda)$. Then $f_\lambda\in\FF(\Om)$ and $\supp f_\lambda\subseteq\lambda K\subseteq\Om$. Moreover, as $f$ is continuous and compactly supported, $f_\lambda\to f$ uniformly on $\Rd$ as $\lambda\to1$. Since $f_\lambda-f$ vanishes outside $K$, it follows that
\[
\|f_\lambda-f\|_1\leq |K|\|f_\lambda-f\|_\infty\to0.
\]
Henceforth assume that $\supp f\subseteq\Om$.

For $h>0$, denote by $\omega_h:=\sum_{k\in\ZZ^d}\delta_{hk}$ the Dirac comb of the lattice $h\ZZ^d$, where~$\delta_y$ denotes the unit point mass at $y$. To retain the values of $f$ at the lattice points, we multiply $\omega_h$ by $f$ and obtain the finite signed measure
\[
\mu_h:=f\cdot\omega_h=\sum_{k\in\ZZ^d}f(hk)\delta_{hk},
\qquad \ft{\mu_h}(\xi)=P_h(h\xi),
\]
where
\[
P_h(t):=\sum_{k\in\ZZ^d}f(hk)\e^{-2\pi\I k\cdot t}.
\]
Since $f$ is compactly supported, $P_h$ is a trigonometric polynomial on $\TT^d$. Furthermore, the sequence $k\mapsto f(hk)$ is positive definite on $\ZZ^d$. By Bochner's theorem~\cite[1.4.3]{RudinGroups} there is a positive measure on $\TT^d$ whose Fourier coefficients are the values $f(hk)$. Since $f$ is even, by uniqueness of Fourier coefficients this measure is $P_h(t)\,\textup{d}t$, where $\textup{d}t$ denotes normalised Haar measure on $\TT^d$. Consequently $P_h\geq0$.

We shall now interpolate between the values of $f$ on $h\ZZ^d$ using a triangle function. Put $Q_h=[-h/2,h/2]^d$ and denote by $u_h:=h^{-d/2}\chi_{Q_h}$ its characteristic function normalised in $L^2(\Rd)$. Then $u_h\star\widetilde{u_h}=\Delta_{2Q_h}$. Define
\[
f_h:= \mu_h \star\Delta_{2Q_h}
=\sum_{k\in\ZZ^d}f(hk)\Delta_{2Q_h}(\,\cdot-hk).
\]
Since $\Delta_{2Q_h}$ vanishes at every non-zero point of $h\ZZ^d$ and equals one at the origin, we have $f_h(hk)=f(hk)$ for every $k\in\ZZ^d$.

For $\ve>0$ we modify $f_h$ by adding a small multiple of $\Delta_{2Q_h}$ so as to make the trigonometric polynomial occurring in its Fourier transform strictly positive. More precisely, put
\[
f_{h,\ve}:=\frac{f_h+\ve\Delta_{2Q_h}}{1+\ve}.
\]
Observe that $f_{h,\ve}(0)=1$. Furthermore, $0\in\supp f$ and $\supp\Delta_{2Q_h}\subseteq[-h,h]^d$. Hence, for sufficiently small $h$,
\[
\supp f_{h,\ve}\subseteq\supp f+[-h,h]^d\subseteq\Om.
\]
Moreover,
\[
\ft{f_{h,\ve}}(\xi)
=|\ft{u_h}(\xi)|^2\frac{P_h(h\xi)+\ve}{1+\ve}\geq0.
\]
Consequently $f_{h,\ve}\in\FF(\Om)$.

We next construct a convolution root of $f_{h,\ve}$. Since $P_h+\ve>0$ on $\TT^d$, the function $t\mapsto\sqrt{(P_h(t)+\ve)/(1+\ve)}$ is smooth, real-valued and even. Denote its Fourier coefficients by $b_k$, $k\in\ZZ^d$, so that
\[
\sqrt{\frac{P_h(t)+\ve}{1+\ve}}
=\sum_{k\in\ZZ^d}b_k\e^{-2\pi\I k\cdot t}.
\]
By evenness and smoothness, the coefficients $b_k$ are real and decrease faster than any power of $1+|k|$. In particular, the series converges absolutely and uniformly. Put
\[
g_{h,\ve}:=\sum_{k\in\ZZ^d} b_k u_h(\,\cdot-hk).
\]
The cubes $hk+Q_h$ have pairwise disjoint interiors. In particular, $g_{h,\ve}$ is real-valued and equals $h^{-d/2}b_k$ almost everywhere on $hk+Q_h$. Hence
\[
\|g_{h,\ve}\|_1=h^{d/2}\sum_{k\in\ZZ^d}|b_k|,
\qquad
\|g_{h,\ve}\|_2^2=\sum_{k\in\ZZ^d}|b_k|^2.
\]
Both quantities are finite. Furthermore, for $x\in hk+Q_h$ we have $|x|\leq h(|k|+\sqrt d/2)$, so that, for every non-negative integer $m$,
\[
\int_{\Rd}(1+|x|)^m|g_{h,\ve}(x)|\,\textup{d}x
\leq h^{d/2}\sum_{k\in\ZZ^d}|b_k|
      \big(1+h(|k|+\sqrt d/2)\big)^m<\infty.
\]
Taking the Fourier transform, we obtain
$$
\ft{g_{h,\ve}}(\xi)
=\ft{u_h}(\xi)\sum_{k\in\ZZ^d}b_k\e^{-2\pi\I hk\cdot\xi}
=\ft{u_h}(\xi)\sqrt{\frac{P_h(h\xi)+\ve}{1+\ve}}.
$$
Consequently $|\ft{g_{h,\ve}}(\xi)|^2=\ft{f_{h,\ve}}(\xi)$, and hence $f_{h,\ve}=g_{h,\ve}\star\widetilde{g_{h,\ve}}$.

It remains to show that $f_{h,\ve}$ tends to $f$. Recall that
\[
\Delta_{2Q_h}(x)=\prod_{j=1}^d(1-|x_j|/h)_+,
\]
where $a_+:=\max\{a,0\}$. The translates of this function by $h\ZZ^d$ sum to one: in each coordinate the two linear weights on the interval between consecutive lattice points sum to one. Consequently,
\begin{align*}
|f_h(x)-f(x)|
&\leq\sum_{k\in\ZZ^d}|f(hk)-f(x)|\Delta_{2Q_h}(x-hk)\\
&\leq\sup_{|y-z|\leq\sqrt d\,h}|f(y)-f(z)|.
\end{align*}
For the last inequality observe that a summand can be non-zero only if $|x-hk|\leq\sqrt d\,h$. Furthermore, $|f|,\Delta_{2Q_h}\leq1$, so that
\[
\|f_{h,\ve}-f\|_\infty
\leq\|f_h-f\|_\infty+\frac{2\ve}{1+\ve}.
\]
By uniform continuity of $f$, the right-hand side tends to zero as $h,\ve\to0+$. Since all the functions under consideration vanish outside $K$, convergence in $L^1(\Rd)$ follows as well.

Returning to the case when we only have $\supp{f} \subseteq K$, take a sequence $\lambda_n\to1$ with $0<\lambda_n<1$. Applying the above construction to $f_{\lambda_n}$, choose $0<h_n<1/n$ and $\ve_n>0$ so that the resulting approximant, which we denote by $f_n$, satisfies
\[
\|f_n-f_{\lambda_n}\|_1<1/n,\qquad
\|f_n-f_{\lambda_n}\|_\infty<1/n.
\]
Let $g_n$ be the root of $f_n$ constructed above. Since $f_{\lambda_n}\to f$ in both norms, the sequences $(f_n)$, $(g_n)$ and $(h_n)$ have the asserted properties.
\end{proof}

For the functions constructed in the proof of Proposition~\ref{proposition:integrable}, the value at the origin and the integral can both be expressed in terms of the coefficients $b_k$. Indeed, since the cubes $hk+Q_h$ have pairwise disjoint interiors,
\[
1=f_{h,\ve}(0)=\norm{g_{h,\ve}}_2^2=\sum_{k\in\ZZ^d} b_k^2,
\qquad
\int_{\Rd}f_{h,\ve}(x)\,\textup{d}x
=h^d\left(\sum_{k\in\ZZ^d} b_k\right)^2.
\]

It follows from Proposition~\ref{proposition:integrable} that, in order to find the value of the Tur\'an constant $\Tu(\Om)$, it suffices to prove
\[
\left(\int_{\Rd}g(x)\,\textup{d}x\right)^2
\leq \Tu(\Om) \int_{\Rd}g(x)^2\,\textup{d}x
\]
for real-valued $g\in L^1(\Rd)\cap L^2(\Rd)$ for which $g\star\widetilde{g}$ vanishes outside $\Om$. Indeed, if this inequality holds, then it holds in particular for the normalised roots of the approximating functions furnished by Proposition~\ref{proposition:integrable}. Passing to the limit in their integrals gives the required upper estimate for every $f\in\FF(\Om)$. Conversely, suppose the conjectured value $\Tu(\Om)$ holds. For any such $g\ne0$, the function $(g\star\widetilde{g})/\|g\|_2^2$ belongs to $\FF(\Om)$, whence
\[
\frac{\left(\int_{\Rd}g(x)\,\textup{d}x\right)^2}{\|g\|_2^2}
\leq \Tu(\Om).
\]

Note that Proposition~\ref{proposition:integrable} concerns the extremal value, and does not assert that an extremal function has an integrable convolution root. In the last section we will return to this and consider another restriction on the admissible functions, namely non-negativity, without imposing a condition on their roots.


\section{The polar body and the Blaschke--Santal\'o inequality} \label{section:polar}

We have seen that the two variants of Tur\'an's problem, the one obtained by requiring a compactly supported convolution root and the original one, have extremal values $\SSS(\Om)=2^{-d}|K|$ and $\Tu(\Om)$, respectively. Now, if we knew that the two values were the same, we could conclude that $K$ is a Tur\'an domain. It is therefore of interest to see by how much the latter quantity can exceed the former.

We shall make use of an argument of Bianchi and Kelly~\cite{Bianchi-Kelly}. Let us first introduce some notation. As above, let $K$ be an origin-symmetric convex body in $\Rd$ and denote by $\Om=K^\circ$ its interior. The polar body of $K$ is defined by
$$
K^*:=\{y\in\Rd:x\cdot y\leq1\text{ for every }x\in K\}.
$$
The quantity $|K|\,|K^*|$ is called the \emph{volume product} of $K$. Denote by $B$ the closed Euclidean unit ball in $\Rd$. As $B^*=B$, the assertion that the volume product is maximal for the ball amounts to showing that $|K|\,|K^*|\leq |B|^2$.

\subsection{Two Fourier extremal problems}

We recall two extremal problems introduced by Bianchi and Kelly in~\cite[Sections~3 and~4]{Bianchi-Kelly}.  These extremal problems are formulated as minimisation problems, whereas we have been concerned with maximising an integral. To see the connection, recall that Fourier transformation interchanges the integral of an admissible function and its value at zero. Let us make precise the effect of this interchange on the two normalisations. In both problems $F\in C(\Rd)$ and $\supp\ft{F}\subseteq K$. In the definition of $\rho(K)$ we allow $F$ to be complex-valued. With this understanding, put
\begin{align*}
\rho(K)&:=\inf\left\{\int_{\Rd}|F|^2:
F\in L^2(\Rd),\ |F(0)|\ge1,\ \supp\ft{F}\subseteq K\right\},\\
\eta(K)&:=\inf\left\{\int_{\Rd}F:
F\in L^1(\Rd),\ F\ge0,\ F(0)\ge1,\ \supp\ft{F}\subseteq K\right\}.
\end{align*}
It is not difficult to see (\cite[(3.2)]{Bianchi-Kelly}) that $\rho(K)=1/|K|$. Indeed, for any function $F$ admissible for $\rho(K)$ we have $\ft{F}\in L^1(\Rd)$, since $\ft{F}$ is square-integrable and supported in~$K$. Hence, by Fourier inversion, the Cauchy--Schwarz inequality and Plancherel's theorem,
$$
1\leq |F(0)|^2=\left|\int_K\ft{F}(\xi)\,\textup{d}\xi\right|^2
\leq |K|\int_{\Rd}|F(x)|^2\,\textup{d}x .
$$
Taking $F=\ft{\chi_K}/|K|$ gives equality, proving the claim. It follows from Proposition~\ref{proposition:Turandomains} that
$$
\rho(K/2)=\frac{1}{|K/2|}=\frac{1}{\SSS(\Om)} .
$$
The reason for considering $\rho(K/2)$ is the following. If $F$ is admissible for $\rho(K/2)$, then $|F|^2$ is admissible for $\eta(K)$. In fact, the Fourier transform of $|F|^2$ is $\ft{F}\star\til{\ft{F}}$ and its support is contained in $K/2-K/2=K$. Hence $\eta(K)\leq\rho(K/2)$.

In the same way as $\rho(K)$ is connected to $|K|$, the value $\eta(K)$ is connected to $\Tu(\Om)$: we have $\eta(K)=1/\Tu(\Om)$. Indeed, let $f$ be admissible for $\Tu(\Om)$ and suppose that $\int_{\Rd} f>0$. As $\hf\geq0$, $\int_{\Rd}\hf=f(0)=1$ and $\widehat{\hf\rule[0pt]{4pt}{0pt} }(x)=f(-x)$, it follows that $\hf/\hf(0)$ is admissible for $\eta(K)$. Therefore,
$$
\eta(K)\leq \frac{1}{\hf(0)}\int_{\Rd}\hf(\xi)\,\textup{d}\xi
=\frac{1}{\int_{\Rd}f(x)\,\textup{d}x}.
$$
Conversely, let $F$ be admissible for $\eta(K)$. Replacing $F(x)$, if necessary, by $(F(x)+F(-x))/2$, we may assume that $F$ is even. This does not change its integral or its value at zero. Then $\ft{F}$ is real-valued and positive definite. Moreover, since $\ft{F}$ is continuous and supported in $K$, it vanishes also on $\partial K$. Hence $\ft{F}/\ft{F}(0)$ is admissible for $\Tu(\Om)$ and
$$
\Tu(\Om)\geq\frac{F(0)}{\int_{\Rd}F(x)\,\textup{d}x}
\geq\frac{1}{\int_{\Rd}F(x)\,\textup{d}x}.
$$
Taking the respective extrema, we therefore obtain
\begin{equation} \label{eq:reciprocals}
\eta(K)=\frac1{\Tu(\Om)}
\le \rho(K/2)=\frac1{\SSS(\Om)} .
\end{equation}
In particular, the conjecture of Kelly and Vaaler as stated in~\cite[Section~4]{Bianchi-Kelly}, namely that $\eta(K)=\rho(K/2)$, is equivalent to the assertion that $K$ is a Tur\'an domain. This equivalence says nothing about the uniqueness of an extremal function.

We have thus reduced the question of estimating $\Tu(\Om)$ from above to that of estimating $\eta(K)$ from below. The latter formulation has the advantage that the functions over which the infimum is taken are non-negative. We shall make use of this fact when integrating their restrictions to lines through the origin.

\subsection{An upper bound for the Tur\'an constant}

In proving the Blaschke--Santal\'o inequality, Bianchi and Kelly~\cite[Section~3]{Bianchi-Kelly} obtained a lower estimate for $\rho(K)$ in terms of $\rho(B)$ and the volume of the polar body of $K$. Let us observe that essentially the same argument applies to the extremal quantity $\eta(K)$ introduced by them in Section~4 of the same paper. We give the details, since it is precisely this latter estimate which is of interest to us in connection with Tur\'an's extremal problem.

Write $S^{d-1}=\partial B$ for the Euclidean unit sphere. We will denote by $\sigma$ the  surface measure on $S^{d-1}$. It is well-known that $|B|=\sigma(S^{d-1})/d$. For $u\in S^{d-1}$ define the support function of $K$ by
$$
h_K(u) := \max_{x\in K}x\cdot u .
$$
For a function $F$ admissible for $\eta(K)$ and $t \in \RR$, Fourier inversion gives
$$
F(tu)=\int_K\ft{F}(y)\e^{2\pi\I t(u\cdot y)}\,\textup{d}y.
$$
Writing $y=su+v$ with $s \in \RR$ and $v\in u^\perp$, and applying Fubini's theorem, we obtain
$$
F(tu)=\int_{\RR}\left(\int_{u^\perp}\ft{F}(su+v)\,\textup{d}v\right)\e^{2\pi\I ts}\,\textup{d}s.
$$
Now, if $su+v\in K$, then $|s|=|u\cdot(su+v)|\leq h_K(u)$, as $K=-K$. Hence the inner integral vanishes for $|s|>h_K(u)$. In other words, the one-dimensional Fourier transform of the function $\RR \ni t\mapsto F(tu)$ is supported in $[-h_K(u),h_K(u)]$.

On the other hand, for $r\geq0$ we have $ru\in K^*$ if and only if $r h_K(u)\leq1$. Hence the reciprocal of the endpoint of the above interval is precisely the distance from $0$ to $\partial K^*$ in the direction $u$. In particular, integration in polar coordinates gives
\begin{equation} \label{eq:polar-radii}
|K^*|=\frac1d\int_{S^{d-1}}\frac{\,\textup{d}\sigma(u)}{h_K(u)^d}.
\end{equation}

The estimate of Bianchi and Kelly reads $\rho(K)\geq |K^*|\rho(B)/|B|$. We have the following analogue for $\eta$.

\begin{lemma} \label{lemma:polar-eta}
Let $K$ be an origin-symmetric convex body in $\Rd$. Then
$$
\eta(K)\geq\frac{|K^*|}{|B|}\eta(B).
$$
\end{lemma}

\begin{proof}
Let $F$ be admissible for $\eta(K)$. As before, we may assume that $F$ is even. Following Bianchi and Kelly~\cite[Section~3]{Bianchi-Kelly}, for $u\in S^{d-1}$ put $R_u(x)=F(|x|u)$ for $x\in\Rd$. In their case one integrates $|R_u|^2$. In our case $R_u$ itself is non-negative and we integrate $R_u$. Indeed, by polar coordinates we have
$$
\int_{\Rd}R_u(x)\,\textup{d}x
=d|B|\int_0^\infty F(ru)r^{d-1}\,\textup{d}r .
$$
Integrating both sides with respect to $u$ we obtain
\begin{equation} \label{eq:rays}
\int_{\Rd}F(x)\,\textup{d}x
=\frac1{d|B|}\int_{S^{d-1}}\int_{\Rd}R_u(x)\,\textup{d}x\,\textup{d}\sigma(u).
\end{equation}

In particular, it follows from \eqref{eq:rays} that $R_u$ is integrable for almost every $u$. Furthermore, it is bounded, since $\ft{F}$ is bounded and compactly supported.

Let us see that $\supp\ft{R_u}\subseteq h_K(u)B$ for almost every $u$. Observe that $R_u(tu)=F(tu)$, as $F$ is even. Thus we know already the support inclusion for the one-dimensional Fourier transform of the restriction of $R_u$ to this line. However, taking the Fourier transform of the restriction and restricting the Fourier transform to the line are two different operations. We therefore give the details of the passage from one to the other in our particular case.

For fixed $u$ the function $t\mapsto F(tu)$ admits the entire extension
$$
F(tu)=\int_K\ft{F}(y)\exp(2\pi\I t\,u\cdot y)\,\textup{d}y,
\qquad t\in\CC .
$$
Since $|u\cdot y|\le h_K(u)$, its modulus is at most $\|\ft{F}\|_1\exp(2\pi h_K(u)|\Im t|)$. Since $F$ is even, this entire function has an expansion $\sum_{n=0}^\infty a_n t^{2n}$. Consequently
$$
\mathcal R_u(z)=\sum_{n=0}^\infty a_n(z_1^2+\cdots+z_d^2)^n
$$
is entire on $\CC^d$. Indeed, for $|z|\leq M$ the series is majorised by $\sum_{n=0}^\infty |a_n|M^{2n}<\infty$. In particular no choice of a square root is involved, even on the set $\sum_j z_j^2=0$. On $\Rd$ this function agrees with $R_u$. Moreover, it satisfies the preceding bound with $|\Im t|$ replaced by $|\Im z|$, as may be seen as follows. Write $z=x+\I y$ with $x,y\in\Rd$ and let $t^2=\sum_{j=1}^d z_j^2$. Then
$$
2(\Im t)^2=|t|^2-\operatorname{Re}(t^2)
=\left|\sum_{j=1}^d z_j^2\right|-|x|^2+|y|^2
\leq 2|y|^2.
$$
Hence $|\Im t|\leq|\Im z|$. For almost every $u$, $R_u$ is both bounded and integrable and hence belongs to $L^2(\Rd)$. Applying the Paley--Wiener theorem for the ball~\cite{SW} to $\mathcal R_u$ gives $\supp\ft{R_u}\subseteq h_K(u)B$, as claimed.

As $R_u$ is non-negative and $R_u(0)=F(0)\geq1$, it follows that $R_u$ is admissible for $\eta(h_K(u)B)$ for almost every $u$. Let $H$ be admissible for $\eta(B)$. For $a>0$ the correspondence $H(x)\mapsto H(ax)$ maps this class bijectively onto that for $\eta(aB)$, since the Fourier transform of $H(a\,\cdot)$ is $a^{-d}\ft{H}(\,\cdot/a)$. Furthermore, the integral is multiplied by $a^{-d}$. Hence
$$
\int_{\Rd}R_u(x)\,\textup{d}x\geq\eta(h_K(u)B)
=\frac{\eta(B)}{h_K(u)^d}.
$$
The reason for keeping track of the dependence on $u$ is now apparent. The factor $h_K(u)^{-d}$ is precisely the one occurring in \eqref{eq:polar-radii}.

Substituting this estimate in \eqref{eq:rays} and using \eqref{eq:polar-radii}, we obtain
$$
\int_{\Rd}F(x)\,\textup{d}x
\geq\frac{\eta(B)}{d|B|}\int_{S^{d-1}}\frac{\,\textup{d}\sigma(u)}{h_K(u)^d}
=\frac{|K^*|}{|B|}\eta(B).
$$
Taking the infimum over all admissible $F$ proves the assertion.

\end{proof}

Let us now return to Tur\'an's extremal problem.

\begin{corollary} \label{corollary:polar-turan}
Let $K$ be an origin-symmetric convex body in $\Rd$ and put $\Om=K^\circ$. Then
\begin{equation} \label{eq:polar-turan}
\frac{|K|}{2^d}\leq\Tu(\Om)\leq\frac{|B|^2}{2^d|K^*|}.
\end{equation}
\end{corollary}

\begin{proof}
The first inequality follows from Proposition~\ref{proposition:Turandomains}. As for the second, we know that $\eta(B)=2^d/|B|$, see~\cite{Siegel,Gorbachev,Kolountzakis-Revesz,Bianchi-Kelly}. Hence, by~\eqref{eq:reciprocals} and Lemma~\ref{lemma:polar-eta},
$$
\frac{1}{\Tu(\Om)}=\eta(K)\geq\frac{|K^*|}{|B|}\eta(B)=\frac{2^d|K^*|}{|B|^2},
$$
which gives the second inequality.
\end{proof}

\begin{remark}
Exactly like in~\cite{Bianchi-Kelly}, Corollary~\ref{corollary:polar-turan} implies the Blaschke--Santal\'o inequality: Every origin-symmetric convex body $K$ satisfies
$$
|K|\,|K^*|\le |B|^2.
$$
It has been proven in~\cite[Theorem~1]{Bianchi-Kelly} that equality in the above relation holds precisely for ellipsoids.
\end{remark}

Let us point out that in the above argument the only body for which we needed to know the value of the Tur\'an constant was the Euclidean ball. Moreover, in passing to the two outer terms in~\eqref{eq:polar-turan} we have lost some information concerning the Tur\'an constant of~$\Om$. We will now make use of this information.

\subsection{The difference of the extremal values}

Indeed, subtracting $|K|/2^d$ from the three terms in~\eqref{eq:polar-turan}, we obtain
\begin{equation} \label{eq:polar-gap}
0 \le \Tu(\Om)-\frac{|K|}{2^d}
\le \frac{|B|^2-|K|\,|K^*|}{ 2^d|K^*|} .
\end{equation}
Hence any improvement on the value given by the generalised triangle function is limited by the deficit in the Blaschke--Santal\'o inequality. In particular, if $K$ is an ellipsoid, the right-hand side vanishes and $K$ is a Tur\'an domain. We should point out that the converse does not hold. Indeed, for $d\geq2$ the cube is a Tur\'an domain, whereas its volume product is strictly smaller than that of the ball.

\subsection{The two deficits}

Let us compare the difference just estimated with the one occurring in Proposition~\ref{proposition:deficit}. There we started with a particular $f=g\star\til{g}$ admissible for $\SSS(\Om)$ and asked how much we could gain by replacing $f$ by $\Delta_K$. Here we started with $\Delta_K$ and asked how much we could gain by allowing all the functions admissible for $\Tu(\Om)$. So, for any such $f$ with a real-valued compactly supported root $g$, we have
\begin{equation} \label{eq:two-deficits}
\Tu(\Om)-\int_{\Rd}f(x)\,\textup{d}x
=\left(\Tu(\Om)-\frac{|K|}{2^d}\right)
+\left(\frac{|K|}{2^d}-\int_{\Rd}f(x)\,\textup{d}x\right).
\end{equation}
Both differences are non-negative by Proposition~\ref{proposition:Turandomains}. Moreover, the second is precisely the difference which we evaluated by averaging the convolution root in Proposition~\ref{proposition:deficit}. As for the first, it is independent of the choice of $g$ and, according to \eqref{eq:polar-gap}, is at most
$$
\frac{|B|^2-|K|\,|K^*|}{2^d|K^*|}.
$$

To see more particularly where the averaging enters, let $C$ be as in Proposition~\ref{proposition:deficit} and recall that $F_C=(\chi_C\star\til{\chi_C})/|C|$. On replacing $f$ by $F_C$ the first difference in \eqref{eq:two-deficits} remains unaltered. Furthermore, of the second difference there remains $2^{-d}|K|-|C|$. Thus, if $C$ is already a translate of $K/2$, averaging followed by normalisation, whenever the average is non-zero, takes us as far as $\Delta_K$. Whether we can get any further is precisely the question whether or not $K$ is a Tur\'an domain.

One should be careful here. Even when $f=\Delta_K$, so that the second difference vanishes, the deficit in the Blaschke--Santal\'o inequality may be strictly positive, as we have just seen in the case of the cube. Thus the latter deficit gives, by \eqref{eq:polar-gap}, an upper estimate for the first difference. It need not give its value.

\begin{remark}
Let us finally point out another way of arriving at the number $2^{-d}|K|$. For $K=-K$, multiplying the sets in the definition of $\Delta_K$ by two gives
$$
\Delta_K(x)=\frac{|K\cap(2x-K)|}{|K|}.
$$
Hence $\Delta_K(x)$ is the proportion of $K$ which, upon reflection in $x$, remains in $K$. Since $\int_{\Rd}\Delta_K=2^{-d}|K|$, the Blaschke--Santal\'o inequality may be written in the form
$$
|K^*|\int_{\Rd}\frac{|K\cap(2x-K)|}{|K|}\,\textup{d}x
\leq\frac{|B|^2}{2^d}.
$$
It is worth noting that the evaluation of this last integral does not require $K$ to be centrally symmetric. Indeed, for an arbitrary convex body $K$, Fubini's theorem and the substitution $y=2x$ give
$$
\int_{\Rd}\frac{|K\cap(2x-K)|}{|K|}\,\textup{d}x
=\frac{1}{2^d|K|}\int_{\Rd}(\chi_K\star\chi_K)(y)\,\textup{d}y
=\frac{|K|}{2^d}.
$$
Therefore bodies of equal volume have the same total integral, although the contributions of individual centres may differ.
\end{remark}


\section{Duality and the restriction to non-negative functions}
\label{section:duality}

Recall that for an origin-symmetric convex body $K$ with $\Om=K^\circ$ we have
\begin{equation}\label{eq:dualbnds}
\frac{|K|}{2^d}\leq\Tu_+(\Om)\leq\Tu(\Om).
\end{equation}
In this section we shall show that equality in the first inequality implies equality in the second. To this end we use the duality argument of Broucke and R\'ev\'esz~\cite{BrouckeRevesz}. The property of the generalised triangle function of importance to us is its strict positivity on $\Om$.

\subsection{Duality for the non-negative admissible functions}

We first obtain the decomposition of the functional which encodes the extremal value $\Tu_+(\Om)$. To this end we fix an appropriate space of functions and consider two cones in that space.

Following~\cite[Section~2]{BrouckeRevesz}, we consider the Wiener amalgam space $W$ of continuous functions $v$ on $\Rd$ for which\footnote{This norm on the Wiener amalgam space has been used in~\cite{C-paper}. While it is invariant under translations by integer vectors, it is not invariant with respect to arbitrary translations.  An equivalent, more commonly used translation invariant norm on $W$ is $\|v\|_W := \sup_{x \in \RR^d} \sum_{k\in\ZZ^d}\sup_{y \in Q}|v(x + y +k)|$, see~\cite{BrouckeRevesz}.}
\[
\|v\|_W:=\sum_{k\in\ZZ^d}\sup_{x\in k+Q}|v(x)|<\infty,
\qquad Q:=[0,1]^d.
\]
In particular, $\|v\|_\infty,\|v\|_1\leq\|v\|_W$. We denote by $X$ the real Banach space of real-valued even functions $f$ for which both $f$ and $\hf$ belong to $W$, equipped with the norm
\[
\|f\|_X:=\|f\|_W+\|\hf\|_W.
\]

First observe that $\FF(\Om)\subseteq X$. Indeed, for $f\in\FF(\Om)$ we have $\supp f\subseteq K$, whence $f\in W$, and, as discussed in Section~\ref{section:triangle}, $\hf\in L^1(\Rd)$. Taking $\vf\in C_c^\infty(\Rd)$ equal to one on~$K$, we have $f=f\vf$ and hence $\hf=\hf\star\ft{\vf}$. Consequently,
\begin{align*}
\|\hf\|_W
&\leq\int_{\Rd}|\hf(y)|\sum_{k\in\ZZ^d}
    \sup_{\xi\in k+Q}|\ft{\vf}(\xi-y)|\,\textup{d}y\\
&\leq 2^d\|\hf\|_1\|\ft{\vf}\|_W<\infty.
\end{align*}
Indeed, for fixed $y$, each cube $k+Q-y$ can be covered by at most $2^d$ cubes of the original grid with the same relative shifts for all $k$. Moreover, $\ft{\vf}\in W$, since it is rapidly decreasing. Thus all the admissible functions belong to $X$; cf.~\cite[Lemma~4.1]{BrouckeRevesz}.

We now separate the condition of positive definiteness from the conditions on the support and the sign of the admissible functions. To this end consider the closed convex cones
\begin{align*}
P&:=\{f\in X:\hf\geq0\},\\
Q_\Om^+&:=\{f\in X:f\geq0,\ f=0\ \text{on }\Rd\setminus\Om\}.
\end{align*}
By Bochner's theorem and Fourier inversion, $P$ consists precisely of the positive definite functions in $X$. On the other hand, $Q_\Om^+$ imposes the conditions of non-negativity and vanishing outside $\Om$. Hence
\[
\FF_+(\Om)=\{f\in P\cap Q_\Om^+:f(0)=1\}.
\]
Denote by $X'$ the continuous dual of $X$. It is known that this dual space consists of mild distributions representable in the form of $\mu+ \widehat{\nu}$, where $\mu, \nu$ are translation bounded, transformable (in the sense of Argabright--de~Lamadrid) measures on $\RR^d$. For a cone $D\subseteq X$, we denote by $D^*$ its dual cone, i.e.,
\[
D^*:=\{\tau\in X':\langle\tau,v\rangle\geq0
                     \text{ for every }v\in D\},
\]
where $\langle\tau,v\rangle$ denotes the value of the functional $\tau$ at $v$.

Let $m$ and $\delta_0$ denote Lebesgue measure and the unit point mass at the origin, respectively. By the above inequalities for the $W$-norm, they define continuous linear functionals on $X$ by
\[
\langle m,f\rangle=\int_{\Rd}f(x)\,\textup{d}x,
\qquad
\langle\delta_0,f\rangle=f(0).
\]
Put $s=\Tu_+(\Om)$. We first show that $s\delta_0-m\in(P\cap Q_\Om^+)^*$. Indeed, if $f\in P\cap Q_\Om^+$ and $f\ne0$, then $f(0)>0$, since $|f(x)|\leq f(0)$ for every $x\in\Rd$. Hence $f/f(0)\in\FF_+(\Om)$ and consequently
\[
\langle s\delta_0-m,f\rangle
=sf(0)-\int_{\Rd}f(x)\,\textup{d}x\geq0.
\]
Thus $s\delta_0-m\in(P\cap Q_\Om^+)^*$.

We seek to express $s\delta_0-m$ as the sum of a functional in $P^*$ and one in $(Q_\Om^+)^*$. For this
purpose we establish the following particular case of the cone duality argument in~\cite{BrouckeRevesz}:
\begin{equation}\label{eq:conesum}
(P\cap Q_\Om^+)^*=P^*+(Q_\Om^+)^*.
\end{equation}
By\footnote{This lemma is a simplified version of the Lemma of Jeyakumar and Wolkowitz from~\cite{JW}. The whole duality argument revolves around the application of this lemma, because the standard criteria, requiring some interior points of the arising cones, cannot work with families of positive definite functions, too thin to have interiors. The novel method of arguing through the use of this lemma for families of positive definite functions was introduced in \cite{Zeitschrift} and in particular for duality questions in \cite{C-paper}.} \cite[Lemma~3.4]{BrouckeRevesz}, it suffices to show that $Q_\Om^+-P=X$. To see this, we adapt the construction in~\cite[Lemma~3.2]{BrouckeRevesz}, noting in particular that our constructed function is non-negative.

Let $f\in X$. We seek a function $q\in Q_\Om^+$ for which $\ft{q}\geq|\hf|$. Choose $0<h<1$ such that $[-h,h]^d\subseteq\Om$ and put $\Delta=\Delta_{2Q_h}$, where $Q_h=[-h/2,h/2]^d$ as in Section~\ref{section:l1_approximation}. Then $\Delta\in\FF_+(\Om)\subseteq X$ and
\[
\ft{\Delta}(\xi)=h^d\prod_{j=1}^d
\left(\frac{\sin(\pi h\xi_j)}{\pi h\xi_j}\right)^2,
\]
where the quotient at zero is understood to be one. In particular, since $h<1$, $\ft{\Delta}$ is strictly positive on $Q$. Put
\[
c:=\min_{\xi\in Q}\ft{\Delta}(\xi)>0,
\qquad
a_k:=\sup_{\xi\in k+Q}|\hf(\xi)|\quad(k\in\ZZ^d).
\]
The numbers $a_k$ give upper estimates for $|\hf|$ on the respective cubes. Since $\sum_{k\in\ZZ^d}a_k = \|\hf\|_W<\infty$, we may define
\[
q(x):=\frac{\Delta(x)}{c}\sum_{k\in\ZZ^d}a_k
             \left|1+\e^{2\pi\I k\cdot x}\right|^2.
\]
Then $q$ is real-valued, even and non-negative, and vanishes outside $\Om$. Moreover, expanding the square and taking Fourier transforms, we obtain
\[
\ft{q}(\xi)=\frac1c\sum_{k\in\ZZ^d}a_k
\big(2\ft{\Delta}(\xi)+\ft{\Delta}(\xi-k)+\ft{\Delta}(\xi+k)\big).
\]
Indeed, modulation preserves the $W$-norm, as does translation by an integer vector.  Hence the series defining $q$ and $\ft{q}$ converge in $W$, and
\[
\|q\|_X\leq\frac4c\|\Delta\|_X\sum_{k\in\ZZ^d}a_k
=\frac4c\|\Delta\|_X\|\hf\|_W.
\]
Thus $q\in Q_\Om^+$. Furthermore, for every $\xi\in k+Q$ we have, by the non-negativity of $\ft{\Delta}$,
\[
\ft{q}(\xi)\geq\frac{a_k}{c}\ft{\Delta}(\xi-k)
\geq a_k\geq|\hf(\xi)|.
\]
Consequently, $q-f\in P$ and $f=q-(q-f)\in Q_\Om^+-P$, proving~\eqref{eq:conesum}.

It follows from~\eqref{eq:conesum} and the fact that $s\delta_0-m\in(P\cap Q_\Om^+)^*$ that there exist continuous linear functionals $\nu\in P^*$ and $\tau\in(Q_\Om^+)^*$ such that
\begin{equation}\label{eq:dualpositive}
s\delta_0-m=\nu+\tau.
\end{equation}
In particular, for $f\in\FF_+(\Om)$ we have
\begin{equation}\label{eq:complementary}
\Tu_+(\Om)-\int_{\Rd}f(x)\,\textup{d}x
=\langle\nu,f\rangle+\langle\tau,f\rangle.
\end{equation}
By the definitions of the two dual cones, both terms on the right-hand side are non-negative. Hence, if $F$ is extremal for $\Tu_+(\Om)$, then
\[
\langle\nu,F\rangle=\langle\tau,F\rangle=0.
\]
For the reduction to non-negative functions, we shall only need the vanishing of $\langle\tau,F\rangle$. We exploit this in the following subsection, without imposing any measure-theoretic condition on $\nu$ or $\tau$.

\pagebreak[3]
\subsection{The reduction to non-negative functions}

We now establish a sufficient condition on an extremal function for $\Tu_+(\Om)$ under which the two extremal values $\Tu_+(\Om)$ and $\Tu(\Om)$ coincide.

\begin{proposition}\label{prop:positive-interior}
Suppose that $F$ is an extremal function for $\Tu_+(\Om)$ and that $F(x)>0$ for every $x\in\Om$. Then $F$ is also extremal for $\Tu(\Om)$.
\end{proposition}

\begin{proof}
Put $s=\Tu_+(\Om)$ and let $\nu\in P^*$ and $\tau\in(Q_\Om^+)^*$ be as in~\eqref{eq:dualpositive}. Since $F$ is extremal for $\Tu_+(\Om)$, it follows from~\eqref{eq:complementary} that
\[
\langle\tau,F\rangle=0.
\]

Let $f\in\FF(\Om)$. We aim to show that $\int_{\Rd}f\leq s$. In order to use the strict positivity of $F$ on $\Om$, we first consider an admissible function whose support is contained in $\Om$.

To this end, for $0<\lambda<1$ put
\[
f_\lambda(x):=f(x/\lambda).
\]
Then $f_\lambda\in\FF(\Om)$, and
\[
\supp f_\lambda\subseteq\lambda K\subseteq\Om.
\]
In particular, $F$ is strictly positive on the compact set $\lambda K$. By the continuity of $F$, the number
\[
c_\lambda:=\min_{x\in\lambda K}F(x)
\]
is strictly positive.

Recall that $|f_\lambda(x)|\leq f_\lambda(0)=1$ for all $x\in\Rd$. Consequently, for $x\in\lambda K$,
\begin{align*}
F(x)+c_\lambda f_\lambda(x)
&\geq F(x)-c_\lambda|f_\lambda(x)|\geq0,\\
F(x)-c_\lambda f_\lambda(x)
&\geq F(x)-c_\lambda|f_\lambda(x)|\geq0.
\end{align*}
Furthermore, outside $\lambda K$ both functions coincide with $F$, since $f_\lambda$ vanishes there. Thus the two functions $F+c_\lambda f_\lambda$ and $F-c_\lambda f_\lambda$ belong to $Q_\Om^+$.

Now, since $\tau\in(Q_\Om^+)^*$ and $\langle\tau,F\rangle=0$, we have
\begin{align*}
0&\leq\langle\tau,F+c_\lambda f_\lambda\rangle
=c_\lambda\langle\tau,f_\lambda\rangle,\\
0&\leq\langle\tau,F-c_\lambda f_\lambda\rangle
=-c_\lambda\langle\tau,f_\lambda\rangle.
\end{align*}
Since $c_\lambda>0$, it follows that $\langle\tau,f_\lambda\rangle=0$.

Evaluating~\eqref{eq:dualpositive} at $f_\lambda$ and using $f_\lambda(0)=1$, we obtain
$$
s-\int_{\Rd}f_\lambda(x)\,\textup{d}x
=\langle\nu,f_\lambda\rangle+\langle\tau,f_\lambda\rangle
=\langle\nu,f_\lambda\rangle\geq0,
$$
where the last inequality follows from $\nu\in P^*$ and $f_\lambda\in P$. Moreover, by a change of variables,
\[
\int_{\Rd}f_\lambda(x)\,\textup{d}x
=\lambda^d\int_{\Rd}f(x)\,\textup{d}x.
\]
Hence $\lambda^d\int_{\Rd}f\leq s$. Letting $\lambda\to1$ gives $\int_{\Rd}f\leq s$, as desired.

Since $f\in\FF(\Om)$ was arbitrary, we conclude that $\Tu(\Om)\leq s=\Tu_+(\Om)$. The reverse inequality follows from~\eqref{eq:dualbnds}. Thus $F$ is extremal for $\Tu(\Om)$.
\end{proof}

Notice that an extremizer in the problem $\Tu(\Omega)$ need not exist, see Ramabulana~\cite{Ramabulana-counterexample} for a counterexample.

\pagebreak[3]
Returning to the study of Tur\'an's domains, we apply the proposition to the generalised triangle function $\Delta_K$. The crucial observation is that its non-zero set is precisely~$\Om$.

\begin{corollary}\label{cor:positive-reduction}
Let $K$ be an origin-symmetric convex body in $\Rd$ and put $\Om=K^\circ$. Then
\[
\Tu_+(\Om)=\frac{|K|}{2^d}
\quad\Longleftrightarrow\quad
\Tu(\Om)=\frac{|K|}{2^d}.
\]
\end{corollary}

\begin{proof}
Suppose first that $\Tu_+(\Om)=2^{-d}|K|$. Since $\Delta_K\in\FF_+(\Om)$ and
\[
\int_{\Rd}\Delta_K(x)\,\textup{d}x=2^{-d}|K|,
\]
the function $\Delta_K$ is extremal for $\Tu_+(\Om)$.

We show that $\Delta_K(x)>0$ for every $x\in\Om$. To this end, fix $x\in\Om$. Since $K=-K$, we have
\[
\frac{x}{2}\in(K/2)^\circ
\qquad\text{and}\qquad
-\frac{x}{2}\in(K/2)^\circ.
\]
Consequently, $x/2\in x+(K/2)^\circ$. Hence the intersection
\[
(K/2)^\circ\cap\big(x+(K/2)^\circ\big)
\]
is a non-empty open set. In particular, it has positive Lebesgue measure, and therefore
\[
\Delta_K(x)=\frac{|(K/2)\cap(x+K/2)|}{|K/2|}>0.
\]
Thus the hypotheses of Proposition~\ref{prop:positive-interior} are satisfied. It follows that
\[
\Tu(\Om)=\Tu_+(\Om)=2^{-d}|K|.
\]

Conversely, suppose that $\Tu(\Om)=2^{-d}|K|$. By~\eqref{eq:dualbnds}, we have
\[
2^{-d}|K|\leq\Tu_+(\Om)\leq\Tu(\Om)=2^{-d}|K|,
\]
which proves the assertion.
\end{proof}

In particular, in order to establish that an origin-symmetric convex body $K$ is a Tur\'an domain, it suffices to prove the estimate $\int_{\Rd}f\leq2^{-d}|K|$ for $f\in\FF_+(\Om)$. We emphasise that the assertion regarding the uniqueness of the extremal function does not follow from this reduction.

\bigskip

\subsection*{Acknowledgements} M. D. Ramabulana was supported by the Carnegie DEAL 3 Postdoctoral Fellowship. Sz. Gy. Révész was supported by the Hungarian National Research, Development and Innovation Office, grant \#s K-147153 and Excellence-151341.

\subsection*{Declaration of generative AI use.} No AI tools have been used in the preparation of the manuscript.


\end{document}